\documentclass[11pt]{article}
\usepackage[T1]{fontenc}
\usepackage[utf8]{inputenc}
\usepackage{lmodern}
\usepackage[margin=1in]{geometry}
\usepackage{microtype}
\usepackage[round]{natbib}
\usepackage{authblk}
\usepackage[hidelinks]{hyperref}
\usepackage{orcidlink}
\usepackage{url}

\providecommand{\tightlist}{\setlength{\itemsep}{0pt}\setlength{\parskip}{0pt}}
\title{POUNCE: a pure-Rust solver for nonlinear, linear, quadratic and
complementarity-constrained optimization}
\author[1]{John R.
Kitchin\,\orcidlink{0000-0003-2625-9232}\thanks{Corresponding author.}}
\author[2]{Johannes P. Dürholt\,\orcidlink{0000-0002-3494-1621}}
\author[3]{Richard Pattison\,\orcidlink{0009-0005-9908-1334}}
\author[4]{David E. Bernal Neira\,\orcidlink{0000-0002-8308-5016}}
\author[5]{Germán Heim\,\orcidlink{0009-0007-9834-7924}}
\author[6]{Frederik Geth\,\orcidlink{0000-0002-9345-2959}}
\author[7]{Devin Griffith\,\orcidlink{0009-0008-8619-0971}}
\affil[1]{Department of Chemical Engineering, Carnegie Mellon
University, Pittsburgh, PA, United States}
\affil[2]{Evonik Operations GmbH, Germany}
\affil[3]{CrossnoKaye, Santa Barbara, CA, United States}
\affil[4]{Davidson School of Chemical Engineering, Purdue University,
West Lafayette, IN, United States}
\affil[5]{Universidad Nacional del Sur, Department of Chemical
Engineering, Bahía Blanca, Buenos Aires, Argentina}
\affil[6]{School of Electrical Engineering and Computer Science, The
University of Queensland, Brisbane, Australia}
\affil[7]{Griffith Decision Science, Richmond, TX, United States}
\date{17 December 2026}

\begin{document}
\maketitle

\section{Summary}\label{summary}

Many problems in engineering and science are optimization problems:
choose the operating conditions of a chemical plant, fit a model to
data, or set the power flows on a grid, subject to physical laws written
as equations and limits written as constraints. POUNCE solves the
continuous ones: smooth nonlinear programs and their linear, quadratic,
conic and complementarity-constrained subclasses. Its nonlinear core
began as a port of Ipopt \citep{Wachter2006}, a widely used
interior-point solver for large, sparse, smooth nonlinear programs.
Around that core it adds engines for linear, convex quadratic and conic
programs, sum-of-squares (Lasserre) relaxations for polynomial
optimization, active-set QP and SQP, parametric sensitivity
\citep{Pirnay2012}, multistart searches for several local minima, and
problems with complementarity constraints (MPCCs), in which one of two
quantities must be zero at every pair.

POUNCE is written entirely in Rust, including its default sparse
symmetric-indefinite linear solver, FERAL \citep{kitchin_2026_23664362}.
It has no Fortran, BLAS or external linear algebra dependency, so it
builds from \texttt{cargo}, installs from \texttt{pip} on Linux, macOS
and Windows, and runs in a web browser through WebAssembly and Pyodide.
It reads AMPL \texttt{.nl} files and is available from Python (a
\texttt{scipy.optimize.minimize}-compatible API and a \texttt{Problem}
API), a C API and a container image. Adapters maintained in the POUNCE
repository, not in the modeling systems themselves, connect it to Pyomo
\citep{Bynum2021}, CasADi \citep{Andersson2019}, Julia through JuMP and
MathOptInterface \citep{Lubin2023, Legat2022}, and GAMS. The source is
at \url{https://github.com/jkitchin/pounce} under the Eclipse Public
License 2.0, and the documentation is at
\url{https://jkitchin.github.io/pounce/}.

POUNCE was built AI-first, and it is designed to be operated by AI
agents as well as people. We set the scope, the architecture and the
standards of evidence; an AI coding agent wrote most of the code, tests
and documentation under them, as described in \textbf{AI usage
disclosure}. Its interior-point loop has an interactive debugger with a
self-describing JSON protocol, an MCP server and an agent skill diagnose
solves, and an independent checker verifies a claimed solution against
the model.

\section{Statement of need}\label{statement-of-need}

Ipopt is a standard local NLP solver in most algebraic modeling systems.
Using it well has a practical cost. Good performance needs a licensed
HSL linear solver \citep{Duff2004}, and the Fortran and C++ toolchain
makes it hard to ship in a Python wheel or a browser and is a challenge
for new users. Teaching, web demonstrations, and research codes that
people install with a single \texttt{pip\ install} all run into this
cost. POUNCE removes all those issues. Its interior-point engine keeps
Ipopt's algorithm, option names and console output, so existing models,
option files and experience carry over practically unchanged.

The second need is for solver features that are usually separate
programs. Interior-point and active-set methods behave differently
depending on problem structure, initialization and whether related
problems are solved repeatedly, which is why Knitro offers several
algorithms \citep{Byrd2006}. POUNCE routes each model to the most
specialized engine it supports. A convex QP goes to a homogeneous
self-dual interior point \citep{Ye1994}, a general NLP to the Ipopt
port, and a model with declared complementarity pairs to a driver that
runs Scholtes regularization \citep{Scholtes2001} and an exact product
formulation, then certifies the answer as strongly or weakly stationary.
Sensitivity of the solution to parameters, a multistart search for
distinct local minima, and a machine-readable JSON solve report are
built in, not add-ons.

Third, users increasingly ask an AI agent to formulate, solve and debug
their models. A conventional solver gives that agent a log to read and
an exit status code. An agent needs an interface it can drive, a
structured record of what the solver did, and a way to check an answer
without trusting the solver that produced it. POUNCE provides these.

The intended users are researchers and students in process systems
engineering, power systems and optimal control. They write models in
Pyomo, CasADi, JuMP or AMPL and need a solver that installs anywhere and
explains its answers.

\section{State of the field}\label{state-of-the-field}

Ipopt \citep{Wachter2006} is the reference for POUNCE's interior-point
engine. MadNLP \citep{Shin2024} is a Julia interior-point solver that
targets GPUs and condensed-space methods. Uno \citep{Vanaret2026} is a
composable C++ framework that can reproduce several existing solver
designs. Clarabel \citep{Goulart2026} is a Rust conic solver for convex
problems only. None of these is a dependency-free, drop-in replacement
for Ipopt that can also be shipped to WebAssembly.

From the KKT factorization of one converged solve, POUNCE computes the
first-order change in the primal solution, the multipliers and the
objective with respect to declared parameters; each further perturbation
costs one back-solve. sIPOPT \citep{Pirnay2012} computes the same step
and fixes and releases bounds when the active set changes, and k\_aug
\citep{Thierry2018} returns the sensitivity matrix and the reduced
Hessian. POUNCE also classifies each bound and inequality as strongly
active, weakly active or inactive, returns directional derivatives at
weakly active ones, and follows a perturbation along its path, recording
each active-set change. A corrector refines the predicted point with
chord steps on one factorization. For a least-squares fit, the same
solve gives the parameter covariance and information matrix and flags
parameters that are unidentifiable.

We built a new solver rather than contribute to an existing one. The
goal was Ipopt's behavior without its toolchain, together with the other
engines, which cannot be added to Ipopt itself and is a different goal
from MadNLP's or Uno's. The Ipopt-derived engine is one of several. It
follows upstream closely enough to compare iterate by iterate, and where
it departs from upstream it does so behind an option whose documented
value restores upstream behavior where possible. The other engines are
checked on their own, against known solutions and published best-known
objectives.

\section{Software design}\label{software-design}

POUNCE is a Cargo workspace of 25 crates, so that each part can be built
and tested on its own: the NLP algorithm (\texttt{pounce-algorithm},
\texttt{pounce-nlp}, \texttt{pounce-restoration}), linear algebra and
linear solvers (\texttt{pounce-linalg}, \texttt{pounce-linsol},
\texttt{pounce-feral}, optional \texttt{pounce-hsl}), the convex and
active-set engines (\texttt{pounce-convex}, \texttt{pounce-qp}),
presolve, sensitivity, multistart, the \texttt{.nl} reader, and the
front ends (CLI, Python, C, WebAssembly).

General nonconvex NLPs receive local solutions. Convex models, and
polynomial problems whose relaxation is certified, receive global
guarantees. Warm starts and the sensitivity tools reuse a factorization
across related solves.

Four design decisions follow from the research setting.

\begin{enumerate}
\def\labelenumi{\arabic{enumi}.}
\tightlist
\item
  \textbf{Upstream parity is the default.} We generally keep Ipopt's
  data flow and option semantics. A fix that changes the trajectory is
  measured against upstream and against the previous release before it
  merges.
\item
  \textbf{One entry point, routing to many engines.} At the default
  \texttt{solver\_selection=auto}, POUNCE classifies each model and
  sends it to the most specialized engine available. Every report
  records which engine answered, so a routing change shows up in the
  record even when the status and objective do not move.
\item
  \textbf{Answers contain their own certificate.} Each solve can emit a
  versioned JSON report. It contains residuals, the iterations spent in
  every re-solve and fallback, and, for complementarity models, the
  stationarity certificate and how complementary the returned point is.
  A companion tool, \texttt{pounce-studio}, diagnoses a solve from that
  report.
\item
  \textbf{Agents are first-class users.} Every capability a person
  reaches through the console is also exposed in a form an agent can
  discover and drive without reading the source.
\end{enumerate}

The fourth decision shapes several components. The \textbf{interactive
debugger} is a debugger for the interior-point loop, modeled on Python's
debugger. It pauses a solve at named checkpoints inside an iteration.
Breakpoints can be set by iteration, on a numeric condition, or on a
solver event. At a pause it can inspect and \emph{modify} the iterate,
the multipliers and the barrier parameter. It can report KKT inertia and
the numerical rank of the equality Jacobian, naming the dependent
constraints. It can rewind to an earlier iterate and re-solve from a
saved point with new options. The same command engine serves two front
ends: a REPL for people (\texttt{-\/-debug}, or
\texttt{-\/-debug-on-error} to stop only when a solve fails) and a
newline-delimited JSON protocol (\texttt{-\/-debug-json}). The
protocol's first message is a handshake that lists every command,
checkpoint, event, metric and capability. An agent can therefore
feature-detect and drive a live solve with no documentation. An
\texttt{ask} command packages the paused state into a prompt for an LLM,
or returns the prompt to an agent that is itself the model.

Around the debugger, POUNCE ships the tools an agent needs to use a
solver well:

\begin{itemize}
\tightlist
\item
  the \texttt{pounce-studio-mcp} server, a Model Context Protocol
  server. It offers post-mortem tools over a finished solve report
  (diagnose, find stalls, compare runs) and a stateful proxy for live
  debug sessions.
\item
  a matching agent skill that installs with \texttt{make\ install-skill}
  and drives the \texttt{pounce-studio} command-line tool. It carries
  recipes for convergence diagnosis, starting-point pre-flight
  (\texttt{pounce\ check-x0}), warm starts and complementarity models.
\item
  \texttt{pounce\ verify}, which re-derives feasibility of a claimed
  solution from the \texttt{.nl} model itself, without rerunning the
  solver or trusting the \texttt{.sol} status line. Checking a solution
  is far cheaper than producing it. That asymmetry lets a small
  deterministic checker serve as the trust anchor when an agent proposes
  an answer.
\end{itemize}

\section{Research impact statement}\label{research-impact-statement}

POUNCE has been public since May 2026 and has had 19 releases.
\texttt{pounce-solver} has been downloaded about 68,000 times from PyPI
since its first release on 25 May 2026, excluding mirrors (about 85,500
including them). \texttt{pyomo-pounce} has been downloaded about 12,700
times excluding mirrors (about 21,000 including them). Hans Mittelmann's
public benchmark of AMPL NLP solvers includes POUNCE
\citep{MittelmannNLP}.

POUNCE is used in research software:

\begin{itemize}
\tightlist
\item
  Opyrability, a process-operability package \citep{Alves2024}, uses
  POUNCE as its default solver.
\item
  SiNDAE, which trains neural differential-algebraic equations by the
  simultaneous approach \citep{Lueg2026}, runs its whole pipeline on
  POUNCE.
\item
  BoFire, a Bayesian optimization framework for real experiments
  \citep{durholt2024bofire}, uses POUNCE by default to compute
  model-based designs of experiments, starting with version 0.6.0.
\item
  oximo, a Rust algebraic modeling library \citep{oximo2026}, has a
  POUNCE backend, and tellegen runs live interactive power-flow analysis
  in the browser on it \citep{talkington2026tellegen}.
\item
  The Julia interface was contributed by power-systems researchers and
  is validated against an optimal power flow adapter.
\end{itemize}

Eleven users besides the lead developer have filed 98 issues, six of
them from outside the author list, and seven contributors have opened 87
pull requests.

On the release benchmark (1,345 problems from the CUTE/Vanderbei AMPL
collection, Mittelmann's NLP set, Maros--Mészáros QPs \citep{Maros1999},
LP collections, and application suites), POUNCE solves 1,309 to strict
optimality, against 1,260 for Ipopt 3.14 with MA57 under the same 300 s
limit. On MacMPEC, it reaches the best known objective on 158 of 178
problems and leaves none unsolved. Performance profiles
\citep{Dolan2002} and the full per-problem tables are in the repository.

\section{AI usage disclosure}\label{ai-usage-disclosure}

Development used Anthropic's Claude through Claude Code (models Opus
4.7, 4.8, 5 and 5.5, Fable 5 and 5.1, Sonnet 5 and 5.5; 3,337 of 4,525
commits), with smaller contributions from OpenAI Codex and GitHub
Copilot. AI-written work includes the Rust port, tests, benchmark
harnesses, documentation, notebooks and a first draft of this paper. We
decided what to build, chose the architecture (a faithful port first,
extensions behind options, engine routing, the evidence-carrying report)
and set how correctness is shown, and when the work was ready to be
merged.

AI-written code is checked against evidence independent of the tests
written alongside it. The strongest check is a fixture sweep. Any change
that can alter the solver's path is run on two Hessian modes and two CPU
architectures, and every line that moves must be explained before merge.
Every release runs the benchmark suites described above and is compared
against upstream Ipopt and published best-known objectives. An
adversarial test harness poses problems with known solutions to every
engine and reports wrong answers.

The authors take full responsibility for the software and this paper.

\section{Author contributions}\label{author-contributions}

John R. Kitchin organized the project. The other authors are listed in
increasing order of their contributions to the repository, measured by
their commits over the project's whole history on GitHub.

\section{Acknowledgements}\label{acknowledgements}

POUNCE's NLP core is a port of Ipopt, by Andreas Wächter, Lorenz T.
Biegler and the COIN-OR community.

\bibliographystyle{plainnat}
\bibliography{references}
\end{document}